\documentclass[a4paper,american,reqno]{amsart}

\newif\ifPreprint \Preprinttrue
\newif\ifSubmission \Submissionfalse

\usepackage{babel}
\usepackage[utf8]{inputenc}
\usepackage[T1]{fontenc}
\usepackage{siunitx}
\usepackage{microtype}
\usepackage[
  top=41.305mm,
  bottom=33.573mm,
  left=40mm,
  right=40mm
]{geometry}
\usepackage{makecell}
\usepackage{tikz}
\usepackage{pgfplots}
\pgfplotsset{compat=1.18}
\usepackage{booktabs}
\usepackage{csquotes}
\usepackage[style = authoryear,
            maxbibnames = 100,
            maxcitenames = 2,
            giveninits = true,
            uniquename = init,
            isbn = false,
            backend = bibtex]{biblatex}
\usepackage[colorlinks,
            citecolor=blue,
            urlcolor=blue,
            linkcolor=blue]{hyperref}

\makeatletter
\patchcmd{\@settitle}{\uppercasenonmath\@title}{\scshape\large}{}{}
\patchcmd{\@setauthors}{\MakeUppercase}{\scshape\normalsize}{}{}
\makeatother

\newtheorem{definition}{Definition}[section]
\newtheorem{remark}[definition]{Remark}
\newtheorem{theorem}[definition]{Theorem}

\newcommand{\define}{\mathrel{{\mathop:}{=}}}

\newcommand{\st}{\text{s.t.}}

\newcommand{\field}{\mathbb}
\newcommand{\naturals}{\field{N}}

\newcommand{\reals}{\field{R}}

\newcommand{\N}{\naturals}

\newcommand{\R}{\reals}

\newcommand{\Defset}[3][\defsep]{\Set{#2#1#3}}

\newcommand{\Set}[1]{\left\{#1\right\}}

\definecolor{crimson2152528}{RGB}{215,25,28}
\definecolor{darkgray176}{RGB}{176,176,176}
\definecolor{lightgray204}{RGB}{204,204,204}
\definecolor{sandybrown25317497}{RGB}{253,174,97}
\definecolor{steelblue44123182}{RGB}{44,123,182}

\title[Continuous Reformulation for MBNLPs]%
{A Continuous Reformulation for MBNLPs\\
  Satisfying Constraint Qualifications}
\author[A. Horländer, M. Schmidt, J. Thürauf]%
{Andreas Horländer, Martin Schmidt, Johannes Thürauf}

\address[A. Horländer, M. Schmidt]{%
  Trier University,
  Department of Mathematics,
  Universitätsring 15,
  54296 Trier,
  Germany}%
\email{horlaender@uni-trier.de}
\email{martin.schmidt@uni-trier.de}

\address[J. Thürauf]{%
  University of Technology Nuremberg,
  Dr.-Luise-Herzberg-Str. 4,
  90461 Nuremberg,
  Germany}%
\email{johannes.thuerauf@utn.de}

\date{\today}

\begin{document}

\begin{abstract}
  We study general mixed-binary nonlinear optimization problems
(MBNLPs)
and present a continuous reformulation of this class of problems.
Our main contribution is to show that the reformulation (under mild assumptions) satisfies standard constraint
qualifications such as the Abadie constraint qualification, the
Mangasarian--Fromovitz constraint qualification, and the linear
independence constraint qualification.
To the best of our knowledge, this observation has not yet been
reported in the literature.
As a by-product, we obtain Karush--Kuhn--Tucker
conditions for the original MBNLP.
Finally, we perform a numerical study on benchmark
instances from the \textsf{MINLPLib}, in which we evaluate
solving the continuous reformulation with a nonlinear optimization
solver in terms of solution times and solution quality, and compare it
to solving the original problem with a state-of-the-art MINLP solver.

\end{abstract}

\keywords{Mixed-integer nonlinear optimization,
Continuous reformulations,
Constraint qualifications%
}
\subjclass[2020]{90-XX,
90C11,
90C30,
90C46%
}

\maketitle

\section{Introduction}

Mixed-binary nonlinear optimization problems (MBNLPs) are challenging
to solve for two reasons: the integrality requirements for some of the
variables and the nonlinearities.
Consequently, solution approaches often try to get rid of one of the
two aspects.
Nonlinearities are often approximated or relaxed by, e.g., piecewise
linear functions.
This requires additional integer variables but then leads to a
mixed-integer or mixed-binary linear optimization problem (MILP) and the
approximation's accuracy can be controlled at the price of more
integer
variables \parencite{Geissler_et_al:2012,Markowitz_Manne:1957,Vielma:2015}.
Another approach is to try to reformulate the binary variables of the
MBNLP by additional continuous variables and constraints.
If possible, this results in a nonlinear optimization problem (NLP)
that hopefully can be solved to local optimality by established NLP
solvers.

The existing literature on such continuous reformulations
highlights the challenge of obtaining a continuous reformulation
that satisfies strong constraint
qualifications (CQs) such as the Mangasarian--Fromovitz CQ (MFCQ) or
the linear independence CQ (LICQ), which are usually required for the
convergence theory of the mentioned NLP solvers.
In what follows, we review the literature in this field and afterward
summarize the main contributions of this paper.

A classic line of research reformulates binary problems as
  continuous problems that contain the bounds $0 \leq x \leq 1$ and
  modify the objective function such that both problems have the same
  global minimizers; see
  \textcite{DeSantis2012_ContinuousReformulationsZeroOne} and the
  references therein.
  For instance, \textcite{DeSantis2012_ContinuousReformulationsZeroOne}
  replace the linear objective of a binary problem by a concave
  function.
  \textcite{Murray2010_NonlinearOptimizationBinaryVariables} add the
  concave penalty term $\gamma \sum_j x_j(1-x_j)$ to the objective,
  which yields the same global minimizers for sufficiently
  large~$\gamma$, and replace the bounds by a logarithmic barrier to
  obtain a sequence of smoothed problems that they solve by a
  continuation method.
  However, constraint qualifications of these continuous
  reformulations are not considered in these works.

Another branch of papers in this field is given by
\textcite{Raghunathan_Biegler:2003,Baumrucker_et_al:2008,%
  Kraemer_et_al:2007,Kraemer_Marquardt:2010,Stein_et_al:2004},
which are mainly motivated by applications in the field of chemical engineering.
\textcite{Raghunathan_Biegler:2003,Baumrucker_et_al:2008} solely
focus on complementarity constraints to model aspects of discrete
nature and already note the implied failure of the MFCQ so that
regularization techniques have to be used in the end; see, e.g.,
\textcite{Hoheisel_et_al:2013,Hu_Ralph:2004,Scheel_Scholtes:2000}.
\textcite{Liberti2021_ContinuousReformulationBinaryVariables}
also replaces $y \in \{0,1\}^p$ by the bounds $0 \leq y \leq 1$
  together with the single equation $\sum_h y_h(1-y_h) = 0$, which
  is, in the presence of the bounds, equivalent to complementarity
  constraints in every component, and uses this reformulation in a
  multi-start heuristic with a local NLP solver for binary linear
  problems.
  Constraint qualifications are not considered in this work.

Instead of complementarity constraints,
\textcite{Kraemer_et_al:2007} use the Fischer--Burmeister function for
reformulating discrete aspects.
Due to the failure of differentiability, this function also needs to
be regularized, again leading to a solution approach solving a
sequence of regularized problems.
The same idea is also followed by \textcite{Kraemer_Marquardt:2010}.

The paper by \textcite{Stein_et_al:2004} is the first one that
analyzes the satisfaction or failure of CQs in greater detail and, hence,
is most likely the first paper that tries to obtain continuous
reformulations that satisfy CQs.
The authors distinguish between approximate and exact
reformulations.
Approximate reformulations are often motivated
by classic regularization techniques for mathematical problems with
complementarity constraints (MPCCs); see the cited papers above.

The techniques developed by
\textcite{Stein_et_al:2004} have been used and extended by
\textcite{Rose_et_al:2016} to solve large-scale and challenging MINLPs
from gas transport optimization.
The latter work is closely related to ours.
  The authors use pseudo NCP functions to reformulate the binary
  variables, and since LICQ holds for their reformulation only for
  some of the states, it can only be checked for a computed solution,
  i.e., a posteriori.
Continuous reformulations have been particularly used to model
discrete aspects of gas transport such as opening or closing of valves
\parencite{Schmidt_et_al:2013,Koch_et_al:ch09:2015} as well as
configuring the actual operation regime of compressor stations
\parencite{Rose_et_al:2016}.
However, such reformulations are not only applicable to these
controllable network devices but are also of great importance when it
comes to sophisticated physics models such as the mixing of
different gas qualities; see \textcite{Hante_Schmidt:2019a}.
Based on the very encouraging numerical evidence in these more
applied papers, \textcite{Schewe_Schmidt:2019c} generalized the idea
and developed a general-purpose primal heuristic that is based on
continuous reformulations of discrete aspects in MINLPs.
It was shown that the method is able to produce feasible solutions for
60\,\% of 662 MINLPLib2 instances \parencite{MINLPLib_Website}
in at most 10 seconds.
The techniques from the latter paper have been incorporated in the
open-source MINLP solver \textsf{SCIP}; see
\textcite{BestuzhevaEtal2021ZR}.
Even more recently, \textcite{Gabriel_et_al:2021a} showed that
continuous reformulations are also well-suited to solve mixed
complementarity problems (MCPs) that include further integrality
conditions on some of the variables of the MCP.

In the light of this literature, the main contributions of this short
paper are the following.
\begingroup
\makeatletter
\def\@listi{\leftmargin\leftmargini \parsep\z@skip
  \topsep=\dimexpr\listisep\relax \itemsep\z@skip
  \listparindent\normalparindent}
\makeatother
\begin{enumerate}
\item[(i)] We present a continuous reformulation of binary
  variables in a given MBNLP that satisfies CQs such as the
  Abadie CQ, MFCQ, and LICQ.
  For this, we introduce only quadratic equations to encode the
  binary variables, and thus use simpler functions than the Fischer--Burmeister
  or circle functions suggested in \textcite{Stein_et_al:2004}.
  Moreover, to obtain a reformulation satisfying CQs, we do not need to relax
  0-dimensional sets (the points 0 and 1 of a binary variable) to
  1-dimensional sets (as it is done with, e.g., two half-lines in
  \textcite{Stein_et_al:2004}).
\item[(ii)] Many MINLP models couple different binary variables via
  exactly-one selection constraints to model one-out-of-$n$ aspects.
  This is usually modeled in generalized disjunctive programming
  problems (GDPs), for which no CQ-satisfying continuous
  reformulations can be found in the literature. While
  \textcite{Stein_et_al:2004} had first ideas in this direction and
  \textcite{Rose_et_al:2016} further analyzed these ideas, the latter
  paper only contains a posteriori conditions for checking CQs.
  Our reformulation can, however, be easily extended to the GDP setting
  without losing CQs.
\end{enumerate}
\endgroup

The remainder of this paper is organized as follows.
Section~\ref{sec:problem-statement} presents the mixed-binary
nonlinear problem under consideration, its continuous reformulation, as well as the basic
definitions.
Afterward, we prove that ACQ, MFCQ, and LICQ hold under rather
mild and natural conditions for our reformulation in
Section~\ref{sec:constraint_qualifications}.
As a by-product, we obtain a KKT theorem for the mixed-binary
nonlinear problem, which we present in Section~\ref{sec:kkt_conditons}.
At the end of this section, we also extend our reformulation to
  generalized disjunctive problems without losing CQs.
Finally, in Section~\ref{sec:numerical-results}, we present some
preliminary numerical results of our continuous reformulation
on instances from the \textsf{MINLPLib}
  \parencite{minlplib_paper} and
compare it with other methods---both in terms of solution times and
solution quality.

\section{Problem Statement and Continuous Reformulation}
\label{sec:problem-statement}

We consider mixed-binary nonlinear optimization problems (MBNLPs) of the form
\begin{subequations}
  \label{prob:MBNLP}
  \begin{align}
    \min_{x_C,x_B} \quad
    &f(x_C,x_B) \\
    \st \quad
    &g_k(x_C,x_B) \geq 0, \quad k \in [m] \define
      \{1,\dots,m\}, \label{prob:MBNLP_g} \\
    &h_k(x_C,x_B) = 0, \quad k \in [l] \define \{1,\dots,l\}, \\
    &x_i \in \{0,1\}, \quad i \in B \subseteq [n] \define
      \{1,\dots,n\} \label{prob:MBNLP_int}, \\
    &x_i \in \R, \quad i \in C \define [n] \setminus B,
  \end{align}
\end{subequations}
with $f,g,h \in \mathcal{C}^1$.
We denote the feasible region of
Problem~\eqref{prob:MBNLP} by $\mathcal{F}$ and for $\hat{x} = (\hat{x}_C,\hat{x}_B) \in \mathcal{F}$ we define $\mathcal{F}_C(\hat{x}_B) \define
\{x_C \in \R^{|C|}: (x_C,\hat{x}_B) \in \mathcal{F}\}$.
Here and in what follows, we denote
the index set of the active inequality
constraints~\eqref{prob:MBNLP_g} at $\hat{x}$ by
\begin{align*}
  \mathcal{A}(\hat{x}) \define \Defset{k \in [m]}{g_k(\hat{x}) =0}
\end{align*}
and make the following definition.
\begin{definition}
  \label{definition:C-CQ}
  Let $\hat{x} = (\hat{x}_C,\hat{x}_B) \in \mathcal{F}$ and denote the
  Jacobians of the active inequality constraints and the equality
  constraints w.r.t.\ $x_C$ at $\hat{x}$ with
  \begin{align*}
    J_{x_C}g_{\mathcal{A}(\hat{x})}(\hat{x})
    &\define
      \begin{bmatrix}
        \nabla_{x_C}g_i(\hat{x})^\top
      \end{bmatrix}_{i \in \mathcal{A}(\hat{x})} \in \R^{|\mathcal{A}(\hat{x})| \times |C|}, \\
    J_{x_C}h(\hat{x})
    &\define
      \begin{bmatrix}
        \nabla_{x_C}h_j(\hat{x})^\top
      \end{bmatrix}_{j \in [l]} \in \R^{l \times |C|}, \\
    D(\hat{x})
    &\define \begin{bmatrix}
      J_{x_C}g_{\mathcal{A}(\hat{x})}(\hat{x}) \\
      J_{x_C}h(\hat{x})
    \end{bmatrix} \in \R^{(|\mathcal{A}(\hat{x})|+l) \times |C|}.
  \end{align*}
  We say that the \emph{C-LICQ} is satisfied at
  $\hat{x}$ if $D(\hat{x})$ has full row rank.
  Moreover, we say that the \emph{C-MFCQ} is satisfied at $\hat{x}$ if
  $J_{x_C}h(\hat{x})$ has full row rank and if a vector
  $d_{x_C} \in \R^{|C|}$ exists such that $\nabla_{x_C} h_j (\hat{x})^\top d_{x_C}
  = 0$ for $j \in [l]$ and~$\nabla_{x_C} g_i (\hat{x})^\top d_{x_C} > 0$
  for all $i \in \mathcal{A}(\hat{x})$.
  Finally, we say that the \emph{C-ACQ} is satisfied
  at~$\hat{x}$ if $T_C(\hat{x}) = L_C(\hat{x})$,
  where
  \begin{align*}
    T_C(\hat{x})
    &\define \Set{
      \begin{aligned}
        d_{x_C} \in \R^{|C|} :\; & \exists (x^\ell)_{\ell \in \N}
        \subseteq \mathcal{F}_{C}(\hat{x}_B),
        (u^\ell)_{\ell \in \N} \subseteq \R : \\
        & x^\ell \to \hat{x}_C, \ u^\ell \searrow 0,
        \frac{x^\ell - \hat{x}_C}{u^\ell} \to d_{x_C}
      \end{aligned}},
    \\
    L_C(\hat{x})
    &\define
      \Defset{ d_{x_C} \in \R^{|C|}}{
      	\nabla_{x_C} g_k(\hat{x})^\top d_{x_C} \ge 0,\, k \in \mathcal{A}(\hat{x}), \
      \nabla_{x_C} h_k(\hat{x})^\top d_{x_C} = 0,\, k \in [l]}.
  \end{align*}
\end{definition}

We now reformulate~\eqref{prob:MBNLP} as
\begin{subequations}
  \label{prob:MBNLP_ref}
  \begin{align}
    \min_{x} \quad
    &f(x_C,x_B) \label{prob:MBNLP_ref_obj} \\
    \st \quad
    &g_k(x_C,x_B) \geq 0, \quad k \in [m] \define \{1,\dots,m\},
      \label{prob:MBNLP_ref_g} \\
    &h_k(x_C,x_B) = 0, \quad k \in [l] \define \{1,\dots,l\}, \\
    &x_i(1-x_i) = 0, \quad i \in B, \label{bin_ref} \\
    &x_C \in \R^{|C|}, \quad x_B \in \R^{|B|}.
  \end{align}
\end{subequations}
The integrality conditions on the variable
vector~$x_B$ have been replaced in the above problem, i.e.,
\eqref{prob:MBNLP_ref} is a purely continuous optimization problem.
Since $x_i(1-x_i) = 0$ holds if and only if $x_i \in \{0,1\}$, the
  feasible set of Problem~\eqref{prob:MBNLP_ref} is~$\mathcal{F}$.

\begin{remark}
  \label{remark:novelty_ref}
  Problem~\eqref{prob:MBNLP_ref} is very similar to the classic MPCC reformulation for MBNLPs that additionally imposes the bound constraints $0 \le x_i \le 1$ for $i \in B$. It is well-known that the MPCC reformulation violates LICQ and MFCQ at every feasible point. However, the bound constraints are redundant as  the constraints~\eqref{bin_ref} already enforce $x_i \in \{0,1\}$ for $i\in  B$. In the following section, we show that formulation~\eqref{prob:MBNLP_ref} satisfies constraint qualifications under reasonable assumptions.
\end{remark}

\section{Constraint Qualifications for MBNLPs}
\label{sec:constraint_qualifications}

We now show that a constraint qualification holds at
$\hat{x} \in \mathcal{F}$ if the
corresponding C-CQ holds at $\hat{x}$.
We start with LICQ.

\begin{theorem}
  \label{theorem:LICQ}
  Assume that C-LICQ is satisfied at~$\hat{x} \in \mathcal{F}$.
  Then, LICQ is satisfied at~$\hat{x}$ for Problem~\eqref{prob:MBNLP_ref}.
\end{theorem}
\begin{proof}
  The Jacobian matrix of the active inequality constraints and
  equality constraints for Problem~\eqref{prob:MBNLP_ref} at $\hat{x}$ is given by
  \begin{align*}
    {J}(\hat{x}) \define J_{(x_C,x_B)}(\hat{x}) =
    \begin{bmatrix}
      D & E \\
      {0} & F
    \end{bmatrix}
  \end{align*}
  with
  \begin{align*}
    D & =
        \begin{bmatrix}
          J_{x_C}g_{\mathcal{A}(\hat{x})}(\hat{x}) \\
          J_{x_C}h(\hat{x})
        \end{bmatrix} \in \R^{(|\mathcal{A}(\hat{x})| + l) \times |C|},
    \\
    E & =
        \begin{bmatrix}
          J_{x_B}g_{\mathcal{A}(\hat{x})}(\hat{x}) \\
          J_{x_B}h(\hat{x})
        \end{bmatrix} \in \R^{(|\mathcal{A}(\hat{x})| + l) \times |B|},
    \\
    F & =
        \begin{bmatrix}
          \text{diag}(1-2\hat{x}_i)_{i \in B}
        \end{bmatrix} \in \R^{|B| \times |B|}.
  \end{align*}
  We use the same notational convention for $J_{x_B}$ as we
  do for $J_{x_C}$ in Definition~\ref{definition:C-CQ}.
  The Jacobian is block upper-triangular.
  Hence, it is sufficient to show that the diagonal blocks $D$ and $F$
  have full row rank.
  Since C-LICQ holds at $\hat{x}$, $D$ has full row rank.
  Moreover, $F$ is a square diagonal matrix with diagonal elements
  $F_{i,i} \in \{-1,1\}$ for $i \in B$, so it also has full row rank.
  Consequently, the Jacobian matrix ${J}$ has full row rank.
\end{proof}

\begin{theorem}
  \label{theorem:MFCQ}
  Assume that C-MFCQ is satisfied at~$\hat{x} \in \mathcal{F}$.
  Then, MFCQ is satisfied at~$\hat{x}$ for Problem~\eqref{prob:MBNLP_ref}.
\end{theorem}
\begin{proof}
  If $J_{x_C}h(\hat{x})$ has full row rank,
  then
  $J_{(x_C,x_B)}h(\hat{x})$ has full row rank.
  Moreover,
  \begin{align*}
    \begin{bmatrix}
      J_{x_C}h(\hat{x}) & J_{x_B}h(\hat{x}) \\
      0 & F
    \end{bmatrix}
  \end{align*}
  has full row rank; see the
  proof of Theorem~\ref{theorem:LICQ}.
  Finally, let $d = (d_{x_C}, 0) \in \R^n$, where $d_{x_C}$ is the
    vector from C-MFCQ.
  Then, $\nabla_{(x_C, x_B)} h_j (\hat{x})^\top d = 0$ for all $j \in [l]$,
    $(1-2\hat{x}_i) d_i = 0$ for all $i \in B$ since $d_{x_B} = 0$, and $\nabla_{(x_C, x_B)} g_i
  (\hat{x})^\top d > 0$ for all $i \in \mathcal{A}(\hat{x})$.
\end{proof}

\begin{theorem}
  \label{theorem:ACQ}
  Assume that C-ACQ is satisfied at~$\hat{x} \in \mathcal{F}$.
  Then, ACQ is satisfied at~$\hat{x}$ for Problem~\eqref{prob:MBNLP_ref}.
\end{theorem}
\begin{proof}
  With $d = (d_{x_C},d_{x_B})$ we define
  \begin{align*}
    T_C(\hat{x})
    &\define \Set{
      \begin{aligned}
        d_{x_C} \in \R^{|C|} :\; & \exists (v^\ell)_{\ell \in \N}
        \subseteq \mathcal{F}_{C}(\hat{x}_B),
        (u^\ell)_{\ell \in \N} \subseteq \R : \\
        & v^\ell \to \hat{x}_C, \ u^\ell \searrow 0,
        \frac{v^\ell - \hat{x}_C}{u^\ell} \to d_{x_C}
      \end{aligned}}, \\
    T(\hat{x})
    &\define \Set{
      \begin{aligned}
        d \in \mathbb{R}^{n} :\; & \exists (x^\ell)_{\ell \in \N}
        \subseteq \mathcal{F},
        (u^\ell)_{\ell \in \N} \subseteq \R : \\
        & x^\ell \to \hat{x}, \ u^\ell \searrow 0,
        \frac{x^\ell - \hat{x}}{u^\ell} \to d
      \end{aligned}}
  \end{align*}
  as well as
  \begin{equation*}
    L_C(\hat{x})
     \define
      \left\{ d_{x_C} \in \mathbb{R}^{|C|} :
      \nabla_{x_C} g_k(\hat{x})^\top d_{x_C} \ge 0,\ k \in
      \mathcal{A}(\hat{x}),\ \nabla_{x_C} h_k(\hat{x})^\top d_{x_C} = 0,\ k \in [l]
      \right\}
  \end{equation*}
  and
  \begin{align*}
  	L(\hat{x})
  	&\define
  	\left\{
  	d \in \mathbb{R}^{n}
  	:
  	\begin{aligned}
  		&\nabla_{(x_C,x_B)} g_k(\hat{x})^\top d \ge 0,
  		&& k \in \mathcal{A}(\hat{x}), \\
  		&\nabla_{(x_C,x_B)} h_k(\hat{x})^\top d = 0,
  		&& k \in [l], \\
  		&(1-2\hat{x}_i)d_i = 0,
  		&& i \in B
  	\end{aligned}
  	\right\}.
  \end{align*}
  It is well-known that $T(\hat{x}) \subseteq
  L(\hat{x})$ holds; see,
  e.g.,~\textcite{nocedal2006numerical}.
  Due to $(1-2\hat{x}_i) \neq 0$, for every $d \in L(\hat{x})$ it holds $d_{x_B} = 0$. Hence,
  \begin{align*}
  	L(\hat{x})
  	= L_C(\hat{x}) \times \{0\}^{|B|}.
  \end{align*}
  Using that the C-ACQ holds at $\hat{x}$, we obtain
  \begin{align*}
    L_C(\hat{x}) \times \{0\}^{|B|}
    = T_C(\hat{x}) \times \{0\}^{|B|}.
  \end{align*}
  Finally, it is easy to see that
  \begin{align*}
    T_C(\hat{x}) \times \{0\}^{|B|} \subseteq T(\hat{x}).
  \end{align*}
  Putting all this together, we get
  \begin{align*}
    L(\hat{x})
    = L_C(\hat{x}) \times \{0\}^{|B|}
    = T_C(\hat{x}) \times \{0\}^{|B|} \subseteq T(\hat{x}),
  \end{align*}
  which completes the proof.
\end{proof}

\begin{remark}
  \label{remark:binary_only}
  Suppose that a constraint $c$ of Problem~\eqref{prob:MBNLP} only
  depends on~$x_B$ and that it is active at~$\hat{x} \in \mathcal{F}$.
  Then, C-LICQ and C-MFCQ are violated at~$\hat{x}$, since the
  gradient of~$c$ w.r.t.~$x_C$ vanishes.
  For the continuous reformulation~\eqref{prob:MBNLP_ref}, LICQ and MFCQ also
  fail because the gradients of
  Constraints~\eqref{bin_ref} span $\{0\} \times \mathbb{R}^{|B|}$ and
  $\nabla c(\hat{x})$ belongs to this subspace.
  In particular, this holds at every feasible point if $c$ is an
  equality constraint.
  However, $c$ is constant on~$\mathcal{F}_C(\hat{x}_B)$ and does not
  affect C-ACQ, so that Theorem~\ref{theorem:KKT} can still be applied.
  The violation of C-LICQ and C-MFCQ can be avoided as follows.
  A constraint \mbox{$c(x_B) \geq 0$} or \mbox{$c(x_B) = 0$} that only
  depends on~$x_B$ can be relaxed to \mbox{$c(x_B) \geq -\theta$} or
  \mbox{$-\theta \leq c(x_B) \leq \theta$}, where \mbox{$\theta > 0$}
  is smaller than \mbox{$|c(b)|$} for every
  \mbox{$b \in \{0,1\}^{|B|}$} violating the constraint.
  This keeps the feasible binary vectors and makes the constraint
  inactive at every feasible point, so that it no longer affects
  C-LICQ and C-MFCQ.
  A concrete example is given in Remark~\ref{remark:GDP}.
\end{remark}

\section{A KKT Theorem for MBNLPs}
\label{sec:kkt_conditons}

We now state necessary optimality conditions for
Problem~\eqref{prob:MBNLP}.

\begin{theorem}
  \label{theorem:KKT}
  Let $\hat{x}=(\hat{x}_C,\hat{x}_B)$ be a local minimizer of
  Problem~\eqref{prob:MBNLP} and assume that either C-ACQ, C-MFCQ, or
  C-LICQ holds at $\hat{x}$.
  Then, there exist Lagrange multipliers $\lambda \in \R^m$
  and $\mu \in \R^l$ so that the following conditions are
    satisfied for $x = \hat{x}$:%
  \begin{subequations}
    \label{eq:KKT_final}
    \begin{align}
      \nabla_{x_C} f(x) - \sum_{j=1}^{m}\lambda_j \nabla_{x_C}g_j(x) -
      \sum_{j=1}^{l} \mu_j \nabla_{x_C} h_j(x) &= 0, \\
      \eqref{prob:MBNLP_g}\text{--}\eqref{prob:MBNLP_int}, \quad
      \lambda \geq 0, \quad
      \lambda^\top g(x) &= 0.
    \end{align}
  \end{subequations}
\end{theorem}
\begin{proof}
  Let $\lambda \in \R^m$, $\mu \in \R^l$, and $\rho \in \R^{|B|}$
  denote the Lagrange multipliers associated with
  the constraints~\eqref{prob:MBNLP_ref_g}--\eqref{bin_ref},
  respectively.
  The KKT conditions of the continuous
  reformulation~\eqref{prob:MBNLP_ref} are given by the primal
  feasibility conditions
  \mbox{\eqref{prob:MBNLP_ref_g}--\eqref{bin_ref}} as
  well as the stationarity conditions
  \begin{subequations}
    \label{eq:KKT_stationarity}
    \begin{align}
      \nabla_{x_C} f(x) - \sum_{j=1}^{m}\lambda_j \nabla_{x_C}g_j(x) -
      \sum_{j=1}^{l} \mu_j \nabla_{x_C} h_j(x)
      &= 0, \\
      \frac{\partial f(x)}{\partial x_i} - \sum_{j=1}^{m}\lambda_j
      \frac{\partial g_j(x)}{\partial x_i} - \sum_{j=1}^{l}\mu_j
      \frac{\partial h_j(x)}{\partial x_i} - \rho_i (1-2x_i)
      &= 0, \quad i \in B,
        \label{eq:KKT_1_2}
    \end{align}
  \end{subequations}
  and the dual feasibility and complementarity constraints
  \begin{align}
  	\label{eq:KKT_compl}
  	\lambda \geq 0, \quad \lambda^\top g(x) = 0.
  \end{align}
  Since $(1-2x_i) \neq 0$, Constraints~\eqref{eq:KKT_1_2} can
  trivially be satisfied by choosing appropriate dual variables
  $\rho_i$ for $i \in B$, which appear nowhere else in the KKT system.
  Using this, the KKT conditions read
  \begin{align*}
  	\nabla_{x_C} f(x) - \sum_{j=1}^{m}\lambda_j \nabla_{x_C}g_j(x) -
  	\sum_{j=1}^{l} \mu_j \nabla_{x_C} h_j(x) &= 0, \\
  	\eqref{prob:MBNLP_ref_g}\text{--}\eqref{bin_ref}, \quad
  	\lambda \geq 0, \quad
  	\lambda^\top g(x) &= 0.
  \end{align*}
  These conditions are equivalent to the conditions in~\eqref{eq:KKT_final}.
  Now, let $\hat{x}=(\hat{x}_C,\hat{x}_B)$ be a local minimizer of
  Problem~\eqref{prob:MBNLP}.
  Since Problems~\eqref{prob:MBNLP} and~\eqref{prob:MBNLP_ref}
    have the same feasible set~$\mathcal{F}$ and the same objective
    function, every local minimizer of Problem~\eqref{prob:MBNLP} is a
    local minimizer of Problem~\eqref{prob:MBNLP_ref}.
    In particular, $\hat{x}$ is a local minimizer of
    Problem~\eqref{prob:MBNLP_ref}.
  With Theorems~\ref{theorem:LICQ}--\ref{theorem:ACQ} and
  the classic KKT theorems under ACQ, MFCQ, or LICQ,
  $\hat{x}$ satisfies the KKT conditions
  of Problem~\eqref{prob:MBNLP_ref} and, hence, the
  conditions in~\eqref{eq:KKT_final}.
\end{proof}

\begin{remark}
  Let $x_B \in \{0,1\}^{|B|}$ denote the binary variables in
  Problem~\eqref{prob:MBNLP}, and for each fixed feasible $x_B$
  consider the resulting nonlinear problem in the continuous
  variables. The KKT system~\eqref{eq:KKT_final} can be interpreted as
  the collection of KKT conditions corresponding to all such
  continuous subproblems. Hence, Theorem~\ref{theorem:KKT} does not
  introduce new optimality conditions, but rather provides a compact
  representation of the KKT systems associated with all feasible
  fixings of the discrete variables.
  The KKT conditions exclude no feasible binary assignment whose
    continuous subproblem has a local minimizer satisfying C-LICQ,
    C-MFCQ, or C-ACQ. Let $\tilde{x}_B$ be a feasible binary assignment
  excluded by the KKT conditions, i.e., no point
  $(x_C,\tilde{x}_B)\in\mathcal{F}$ satisfies~\eqref{eq:KKT_final}. If
  C-LICQ, C-MFCQ, or C-ACQ held at a local minimizer of the NLP
  subproblem obtained by fixing $x_B=\tilde{x}_B$, then
  Theorem~\ref{theorem:KKT} would force this minimizer to satisfy the
  KKT conditions, which is a contradiction. Hence, such an
  exclusion can only occur if the subproblem either has no attained
  minimizer (e.g., because it is unbounded) or fails all three
  constraint qualifications at every one of its local minimizers.
  Note that the results of Theorems~\ref{theorem:LICQ},
    \ref{theorem:MFCQ}, \ref{theorem:ACQ}, and~\ref{theorem:KKT}
    can be generalized to the mixed-integer setting with bounded
    integer variables by replacing each integer variable by its binary
    expansion.
    The proofs of Theorems~\ref{theorem:LICQ}--\ref{theorem:ACQ}
    remain valid for the resulting MBNLP, since they do not use how the
    constraints depend on the binary variables.
\end{remark}

\begin{remark}[A continuous reformulation for generalized disjunctive programs]
  \label{remark:GDP}
  Consider the generalized disjunctive program (GDP)
  \begin{subequations}
    \label{prob:GDP}
    \begin{align}
      \min_{x \in \R^{n_x}} \quad &f(x) \\
      \st \quad &g(x) \geq 0, \quad h(x) = 0 \label{eq:GDP_gh} \\
                                  &\bigvee_{i \in D} \begin{pmatrix}
                                    x_i = 1 \\ g^i(x) \geq 0 \\ h^i(x) = 0
                                  \end{pmatrix}, \label{eq:GDP_disjuncts} \\
                                  &\sum_{i \in D}x_i = 1, \label{eq:GDP_states} \\
                                  &x_i \in \{0,1\}, \quad i \in B \label{eq:GDP_binaries}
    \end{align}
  \end{subequations}
  with continuously differentiable functions $f:\R^{n_x} \rightarrow \R$, $g:\R^{n_x} \rightarrow \R^m$, $h:\R^{n_x} \rightarrow \R^l$, $g^i:\R^{n_x} \rightarrow \R^{m_i}$, and $h^i:\R^{n_x} \rightarrow \R^{l_i}$ for $i \in D \subseteq B$.
  In the following, we do not consider the global constraints~\eqref{eq:GDP_gh}, because we can move them into every disjunct in~\eqref{eq:GDP_disjuncts}.
  We introduce slack variables $\eta^i_k$ for $i \in D$ and $k \in [l_i] \define \{1,\dots,l_i\}$ as well as $\xi^i_k$ for $i \in D$ and $k \in [m_i] \define \{1,\dots,m_i\}$. We thus reformulate Problem~\eqref{prob:GDP} as
  \begin{subequations}
    \label{prob:GDP_ref}
    \begin{align}
      \min_{x \in \R^{n_x}, \xi \in \R^z, \eta \in \R^{r}} \quad &f(x) \\
      \st \quad &g_k^i(x) + (1-x_i)\xi_k^i \geq 0, \quad k \in [m_i], \quad i \in D, \label{prob:GDP_ref_local_g} \\
                                                                       &h_k^i(x) + (1-x_i)\eta_k^i = 0, \quad k \in [l_i], \quad i \in D, \label{prob:GDP_ref_local_h} \\
                                                                       &x_i(1-x_i) = 0, \quad i \in B, \label{prob:GDP_bin_ref} \\
                                                                       & \alpha \leq \sum_{i \in D}x_i \leq \beta, \label{prob:GDP_ref_alpha_beta}
    \end{align}
  \end{subequations}
  with $z = \sum_{i \in D} m_i$, $r = \sum_{i \in D} l_i$, $C = \{1,\dots,n_x\}\setminus B$, $\alpha \in (0,1)$, and $\beta \in (1,2)$.
  Constraints~\eqref{prob:GDP_bin_ref} replace the binary condition~\eqref{eq:GDP_binaries} and Constraint~\eqref{prob:GDP_ref_alpha_beta} replaces~\eqref{eq:GDP_states}. With that, Constraints~\eqref{prob:GDP_ref_local_g}--\eqref{prob:GDP_ref_local_h} model the disjuncts in~\eqref{eq:GDP_disjuncts}.
  Note that Constraints~\eqref{prob:GDP_ref_alpha_beta} are never active at a feasible point of~\eqref{prob:GDP_ref}.
  Constraint~\eqref{prob:GDP_ref_alpha_beta} relaxes the equation
    \mbox{$\sum_{i \in D} x_i = 1$} as described in
    Remark~\ref{remark:binary_only}, for example with
    \mbox{$\alpha = 1 - \theta$} and \mbox{$\beta = 1 + \theta$}.
  Since the slack variables are free, $x$ is feasible for
    Problem~\eqref{prob:GDP} if and only if $(x,\xi,\eta)$ is feasible
    for Problem~\eqref{prob:GDP_ref} for some~$(\xi,\eta)$.
    Problem~\eqref{prob:GDP_ref} is the reformulation~\eqref{prob:MBNLP_ref}
    of the MBNLP with continuous variables $(x_C,\xi,\eta)$ and binary
    variables~$x_B$.

  Let $(\hat{x},\hat{\xi},\hat{\eta})$ be feasible for
    Problem~\eqref{prob:GDP_ref}.
    Since $\hat{x}_B$ is binary, $\alpha \in (0,1)$, and $\beta \in (1,2)$,
    Constraint~\eqref{prob:GDP_ref_alpha_beta} forces \mbox{$\sum_{i \in D} \hat{x}_i = 1$},
    so that there is exactly one \mbox{$i^* \in D$}
    with \mbox{$\hat{x}_{i^*} = 1$}.
    The constraints of the non-selected disjuncts are trivial but add rows
    to the Jacobian.
    Without them, Problem~\eqref{prob:GDP_ref} is of the form of
    Problem~\eqref{prob:MBNLP_ref}, so that
    Theorems~\ref{theorem:LICQ}--\ref{theorem:ACQ} would apply, where the
    slack variables of the disjunct~$i^*$ do not enter the C-LICQ,
    C-MFCQ, and C-ACQ since \mbox{$1 - \hat{x}_{i^*} = 0$}.
    However, each trivial constraint has its own slack variable with
    coefficient \mbox{$1 - \hat{x}_i = 1$} that occurs in no other
    constraint.
    On the feasible set near~$\hat{x}$, they read
    \mbox{$\xi^i_k \geq -g^i_k(x)$} and \mbox{$\eta^i_k = -h^i_k(x)$},
    so that each of them only bounds or determines its own slack variable
    by the remaining variables, and adding them therefore preserves LICQ,
    MFCQ, and ACQ.
    Hence, if LICQ (MFCQ, ACQ) holds at~$\hat{x}$ w.r.t.~$x_C$ for the
    constraints \mbox{$g^{i^*}(x) \geq 0$} and \mbox{$h^{i^*}(x) = 0$} of the
    disjunct~$i^*$, then LICQ (MFCQ, ACQ) is satisfied
    at $(\hat{x},\hat{\xi},\hat{\eta})$ for
    Problem~\eqref{prob:GDP_ref}.
\end{remark}

\section{Numerical Results}
\label{sec:numerical-results}

In this section, we brief\/ly present numerical results obtained by
solving instances from the \textsf{MINLPLib} \parencite{minlplib_paper}.
To this end, we compare the following approaches.

\begin{description}
\item[\textsf{CR}] The continuous
  reformulation~\eqref{prob:MBNLP_ref} solved with \textsf{Ipopt}.
  The solver is started at $x_i = 0.5$ for all $i \in B$ and at
    the initial values given in the instance file for all other
    variables.
  Constraints that depend only on the binary variables are relaxed
    as in Remark~\ref{remark:binary_only} with
    \mbox{$\theta = \min\{\delta/2, 1/2\}$}, where $\delta$ is the
    smallest positive violation of such a constraint on a binary
    vector.
    For most instances, constraints that depend only on binary
    variables are either absent or affine with integer coefficients and
    bounds, so that every violation is at least one and
    \mbox{$\theta = 1/2$} can be used.
    For the remaining instances, we compute $\theta$ from the smallest
    violation on the binary vectors, either from the data of the
    constraint or by trying all binary vectors.\footnote{We
        determine $\delta$ and $\theta$ for each such constraint
        separately.
        If the constraint is affine with integer coefficients and
        bounds, all violations are integers, so that $\delta \geq 1$
        and \mbox{$\theta = 1/2$}.
        Otherwise, if it has at most 16 binary variables, we enumerate
        all binary vectors and take the smallest violation larger than
        $10^{-9}$ as~$\delta$, with \mbox{$\theta = 1/2$} if no binary
        vector violates the constraint.
        If it has more than 16 binary variables and is affine with data
        that have at most six decimals, scaling by the smallest suitable
        power~$10^p$ makes all violations multiples of~$10^{-p}$, so
        that we use \mbox{$\theta = \min\{1/2, 10^{-p}/2\}$}.
        Any other constraint is not relaxed.}
    A binary variable~$x_i$ that is fixed by its bounds to a value
    \mbox{$v \in \{0,1\}$} gets the bounds
    \mbox{$v - 1/2 \leq x_i \leq v + 1/2$} in the reformulation,
    whereas the bounds of all other binary variables are removed.
\item[\textsf{CR+}] First, \textsf{CR} is applied.
  If its run of \textsf{Ipopt} does not terminate successfully, we
  solve the continuous relaxation of~\eqref{prob:MBNLP} with
  \textsf{Ipopt} (started as above) and, if this succeeds, re-optimize
  the continuous reformulation~\eqref{prob:MBNLP_ref} using
  \textsf{Ipopt} from the following starting point.
    The binary variables are set to the rounded values of the solution
    of the relaxation, which are then repaired as described below.
    A continuous variable is set to its value in this solution only if
    both of its bounds are finite and nonzero and the value lies
    between them.
    All other continuous variables keep the initial values of the
    instance file.
\item[\textsf{SCIP}] The MBNLP~\eqref{prob:MBNLP} solved with
  \textsf{SCIP}.
\item[\textsf{SCIP-FF}] The MBNLP~\eqref{prob:MBNLP} solved with
  \textsf{SCIP} and the solution process is stopped when the first
  integer-feasible point is found.
\end{description}
The rounded point of the relaxation can violate, among others,
  constraints of the MBNLP that depend only on the binary variables.
  In preliminary tests, we observed that runs of \textsf{Ipopt} on the
  continuous reformulation can end at a point of local infeasibility
  where some binary variables stay at~$1/2$.
  The gradient of \mbox{$x_i(1-x_i)$} vanishes at \mbox{$x_i = 1/2$}, so
  that the equality-constraint Jacobian of
  Problem~\eqref{prob:MBNLP_ref} is rank deficient at every such
  infeasible point.
  Therefore, \textsf{CR+} includes a repair step, in which a local
  search is used to round the variables \mbox{$x_i$, $i \in B$}.
  The local search ensures that constraints that only depend on the
  variables \mbox{$x_i$, $i \in B$}, are satisfied by the rounded point.

Method \textsf{SCIP} aims to compute globally optimal solutions to the
MBNLP~\eqref{prob:MBNLP} while \textsf{CR} and \textsf{CR+} are
designed to compute KKT points of the continuous
reformulation~\eqref{prob:MBNLP_ref}, i.e., candidates for local
  minimizers of Problem~\eqref{prob:MBNLP_ref} and, hence, of
  Problem~\eqref{prob:MBNLP}.
Method \textsf{SCIP-FF} only computes feasible points of
Problem~\eqref{prob:MBNLP} with no guarantee for local optimality.

\subsection{Software and Hardware}

Our code is written in \textsf{Python}~3.11.15 and uses
\textsf{Pyomo}~6.10.0 \parencite{bynum2021pyomo}.
All MBNLPs are solved with \textsf{SCIP}~10.0.2
\parencite{hojny2025scip} having \textsf{Ipopt}~3.14.19
\parencite{wachter2006ipopt} as the internal NLP solver, which uses
\textsf{MA86} as its internal linear solver.
\textsf{Gurobi}~12.0.0 \parencite{gurobi} is used for solving
the LP subproblems.
We solve Reformulation~\eqref{prob:MBNLP_ref} with
\textsf{Ipopt}~3.14.19 (again using \textsf{MA86}).

All computations have been executed on the high-performance cluster
``Elwetritsch'' at RPTU Kaiserslautern-Landau, which is part of the ``Alliance
of High Performance Computing Rheinland-Pfalz'' (AHRP). We used a
single Intel XEON SP 6126 core with 2.6~GHz and a maximum of 30~GB
RAM.
Apart from the settings mentioned in this section, all solver
  parameters are at their default values.
  Every method has a time limit of 3600 seconds.
Our code and the test instances are publicly available at
\url{https://github.com/AndreasHorlaender/Cont-Reform-with-CQ}.
The mathematical results have also been formalized in \textsf{Lean}~4,
  and the formalization is published alongside the code in the
  same repository.

\subsection{Test Instances}

We start with all 877 \textsf{MINLPLib} instances that contain binary
variables and that are available as \texttt{.py} files.
First, we exclude 133 instances that cannot be loaded by
\textsf{Pyomo}.
Second, we discard 28~instances involving general integer variables.
Third, we remove 47 of 91 instances with more equality
  constraints than continuous variables, namely those in which this
  remains true after relaxing the constraints that depend only on the
  binary variables as in Remark~\ref{remark:binary_only}.
  Then, the Jacobian of the remaining equality constraints w.r.t.\ the
  continuous variables cannot have full row rank, so that C-LICQ and
  C-MFCQ fail at every feasible point, irrespective of the binary
  vector.
  The other instances are kept since the relaxation turns enough
  equality constraints into inequality constraints.
Fourth, we do not consider 16 instances that contain only binary
  variables, since for them the NLP with fixed binaries has no
  variables.
After these steps, 653 instances remain.
Finally, we exclude 36 instances that can be solved by all methods
in under one second, as well as 33 instances that cannot be solved
by any method within the time limit.
Here, \textsf{CR} and \textsf{CR+} solve an instance if
  \textsf{Ipopt} terminates with status optimal or locally optimal,
  \textsf{SCIP} solves it if it terminates with status optimal, and
  \textsf{SCIP-FF} solves it if it finds a feasible point.
The remaining 584 instances form our test set.

\subsection{Numerical Results}

Table~\ref{tab:term_cond} shows the termination statuses for the
tested methods.
\textsf{CR} terminates successfully on 28\,\% of the
instances while \textsf{CR+} does so on 57\,\%.
Thus, \textsf{CR+} solves 171 instances more than \textsf{CR}.
Note that \textsf{CR+} returns the same point as \textsf{CR} on every
  instance that \textsf{CR} solves.
\textsf{CR} never reached the time limit; \textsf{CR+}
  reached it on only one instance, indicating that even if these methods fail, they
  typically do so quickly.
This observation is also supported by Table~\ref{tab:runtimes}.

\begin{table}
  \caption{Termination statuses of the methods \textsf{CR},
    \textsf{CR+}, \textsf{SCIP}, and
    \textsf{SCIP-FF} for the instances of our test set. Note that
    ``Infeasible'' refers to the exit status of \textsf{Ipopt} and not
    the instance itself.
    ``Max Iterations'' means that the solver reached its
    iteration limit and ``Solver Error'' that it stopped with an
    error.}
  \label{tab:term_cond}
  \centering
  \begin{tabular}{lrrrrr}
    \toprule
    Method & Solved & Time Limit & Infeasible & Max Iterations & Solver Error \\
    \midrule
    \textsf{CR} & \num{164} & --- & \num{384} & \num{17} & \num{19} \\
    \textsf{CR+} & \num{335} & \num{1} & \num{220} & \num{9} & \num{19} \\
    \textsf{SCIP} & \num{345} & \num{233} & --- & --- & \num{6} \\
    \textsf{SCIP-FF} & \num{572} & \num{11} & --- & --- & \num{1} \\
    \bottomrule
  \end{tabular}
\end{table}

\begin{table}
  \caption{Runtimes in seconds of the methods \textsf{CR} and
    \textsf{CR+} for the
    instances on which they failed without reaching the time
    limit.
    Note that ``Infeasible'' refers to the exit status of
    \textsf{Ipopt} and not the instance itself while ``Other Failed
    Instances'' refers to the status ``Max Iterations'' or ``Solver Error''.}
  \label{tab:runtimes}
  \centering
  \begin{tabular}{l r r r r r r}
    \toprule
    & \multicolumn{3}{c}{Infeasible} & \multicolumn{3}{c}{Other Failed Instances} \\
    \cmidrule(r){2-4}
    \cmidrule(r){5-7}
    Method & Min & Max & Median & Min & Max & Median \\
    \midrule
    \textsf{CR} & \num{0.1} & \num{2499.2} & \num{1.2} & \num{0.2} & \num{1066.9} & \num{5.6} \\
    \textsf{CR+} & \num{0.3} & \num{2349.7} & \num{3.0} & \num{0.4} & \num{1371.7} & \num{55.4} \\
    \bottomrule
  \end{tabular}
\end{table}

\begin{figure}
  \centering
  \newlength{\figwidth}
  \newlength{\figheight}
  \setlength{\figwidth}{0.50\textwidth}
  \setlength{\figheight}{0.33\textwidth}
  \begin{minipage}{0.49\textwidth}
    \centering
    \begin{tikzpicture}

\definecolor{darkgray176}{RGB}{176,176,176}
\definecolor{lightgray204}{RGB}{204,204,204}
\definecolor{ecdfcolora}{HTML}{FDAE61}
\definecolor{ecdfcolorb}{HTML}{D7191C}
\definecolor{ecdfcolorc}{HTML}{2C7BB6}

\begin{axis}[
axis on top,
height=\figheight,
legend cell align={left},
legend columns=2,
legend style={
  font=\tiny,
  fill opacity=0.8,
  draw opacity=1,
  text opacity=1,
  at={(0.97,0.03)},
  anchor=south east,
  draw=lightgray204
},
legend image post style={scale=0.5, yshift=0.5ex},
log basis x={10},
tick align=outside,
tick pos=left,
width=\figwidth,
tick label style={font=\scriptsize},
x grid style={darkgray176},
xmajorgrids,
xmin=1, xmax=3700,
xmode=log,
xtick style={color=black},
xtick={1,10,100,1000},
xticklabels={
  \(\displaystyle {10^{0}}\),
  \(\displaystyle {10^{1}}\),
  \(\displaystyle {10^{2}}\),
  \(\displaystyle {10^{3}}\)
},
y grid style={darkgray176},
ymajorgrids,
ymin=0, ymax=1,
ytick style={color=black},
yticklabel style={
    /pgf/number format/.cd,
    fixed,
    fixed zerofill,
    precision=1
}
]
\addplot [ultra thick, ecdfcolora, const plot mark left, solid]
table {%
1 0.403614
1.00679 0.406627
1.01978 0.409639
1.02393 0.412651
1.02403 0.415663
1.0261 0.418675
1.02745 0.421687
1.03499 0.424699
1.03654 0.427711
1.03847 0.430723
1.04345 0.433735
1.05363 0.436747
1.06208 0.439759
1.07254 0.442771
1.0743 0.445783
1.09813 0.448795
1.10835 0.451807
1.10955 0.454819
1.11344 0.457831
1.1176 0.460843
1.12065 0.463855
1.13055 0.466867
1.13584 0.46988
1.13719 0.472892
1.14003 0.475904
1.14017 0.478916
1.14984 0.481928
1.17188 0.48494
1.17728 0.487952
1.18541 0.490964
1.18678 0.493976
1.20089 0.496988
1.23709 0.5
1.23735 0.503012
1.27785 0.506024
1.27974 0.509036
1.28054 0.512048
1.31179 0.51506
1.31218 0.518072
1.33974 0.521084
1.34082 0.524096
1.34125 0.527108
1.35307 0.53012
1.36307 0.533133
1.40394 0.536145
1.41671 0.539157
1.42053 0.542169
1.45025 0.545181
1.45792 0.548193
1.45885 0.551205
1.48739 0.554217
1.48973 0.557229
1.49419 0.560241
1.50752 0.563253
1.50817 0.566265
1.51401 0.569277
1.54305 0.572289
1.5568 0.575301
1.56113 0.578313
1.56925 0.581325
1.58404 0.584337
1.59277 0.587349
1.61576 0.590361
1.63184 0.593373
1.68371 0.596386
1.73235 0.599398
1.74847 0.60241
1.78322 0.605422
1.78994 0.608434
1.80448 0.611446
1.818 0.614458
1.81812 0.61747
1.83923 0.620482
1.87487 0.623494
1.9068 0.626506
1.91293 0.629518
1.93332 0.63253
1.97399 0.635542
1.97546 0.638554
2.02995 0.641566
2.03851 0.644578
2.082 0.64759
2.10532 0.650602
2.12555 0.653614
2.16102 0.656627
2.16517 0.659639
2.17485 0.662651
2.21411 0.665663
2.23168 0.668675
2.24177 0.671687
2.2418 0.674699
2.26848 0.677711
2.28566 0.680723
2.3066 0.683735
2.31655 0.686747
2.31704 0.689759
2.33917 0.692771
2.34431 0.695783
2.39596 0.698795
2.44068 0.701807
2.50418 0.704819
2.51257 0.707831
2.56204 0.710843
2.57362 0.713855
2.59442 0.716867
2.60527 0.71988
2.66224 0.722892
2.72228 0.725904
2.78829 0.728916
2.8596 0.731928
2.87165 0.73494
2.95519 0.737952
2.9851 0.740964
2.99251 0.743976
3.00077 0.746988
3.02238 0.75
3.0236 0.753012
3.08357 0.756024
3.09412 0.759036
3.18423 0.762048
3.20903 0.76506
3.29253 0.768072
3.30073 0.771084
3.31245 0.774096
3.54185 0.777108
3.5751 0.78012
3.59591 0.783133
3.6736 0.786145
3.72245 0.789157
3.7373 0.792169
3.73935 0.795181
3.81935 0.798193
3.85314 0.801205
3.87909 0.804217
3.92134 0.807229
3.97163 0.810241
4.22763 0.813253
4.23331 0.816265
4.24748 0.819277
4.2531 0.822289
4.27122 0.825301
4.5534 0.828313
4.61416 0.831325
4.6246 0.834337
4.74391 0.837349
4.76448 0.840361
4.85518 0.843373
4.86687 0.846386
4.90389 0.849398
5.14035 0.85241
5.29925 0.855422
5.30811 0.858434
5.32841 0.861446
5.49746 0.864458
5.52737 0.86747
5.73778 0.870482
5.74138 0.873494
5.91555 0.876506
5.91983 0.879518
6.02729 0.88253
6.03589 0.885542
6.09508 0.888554
6.19347 0.891566
6.35686 0.894578
6.49201 0.89759
6.90509 0.900602
7.14993 0.903614
7.34367 0.906627
7.45626 0.909639
7.937 0.912651
8.08029 0.915663
8.16903 0.918675
8.20447 0.921687
8.41743 0.924699
8.64477 0.927711
9.0318 0.930723
9.39749 0.933735
9.92323 0.936747
10.0062 0.939759
10.1312 0.942771
10.6279 0.945783
12.204 0.948795
12.8991 0.951807
14.9397 0.954819
16.2142 0.957831
16.9432 0.960843
20.6783 0.963855
21.016 0.966867
29.0256 0.96988
31.5037 0.972892
33.348 0.975904
42.2638 0.978916
46.727 0.981928
360.525 0.98494
815.796 0.987952
1302.15 0.990964
1973.14 0.993976
2615.16 0.996988
3700 0.996988
};
\addlegendentry{\textsf{CR+}}
\addplot [ultra thick, ecdfcolorb, const plot mark left, dotted]
table {%
1 0.060241
1.01791 0.063253
1.01828 0.0662651
1.06174 0.0692771
1.06735 0.0722892
1.08166 0.0753012
1.08593 0.0783133
1.138 0.0813253
1.17194 0.0843373
1.20189 0.0873494
1.27843 0.0903614
1.34174 0.0933735
1.38535 0.0963855
1.44649 0.0993976
1.47456 0.10241
1.47519 0.105422
1.50877 0.108434
1.53052 0.111446
1.72514 0.114458
1.72563 0.11747
1.7423 0.120482
1.76899 0.123494
1.80749 0.126506
1.81491 0.129518
1.89869 0.13253
1.94397 0.135542
1.99726 0.138554
2.05688 0.141566
2.07486 0.144578
2.08994 0.14759
2.09702 0.150602
2.16991 0.153614
2.21439 0.156627
2.23843 0.159639
2.25059 0.162651
2.27513 0.165663
2.33094 0.168675
2.34418 0.171687
2.46209 0.174699
2.4785 0.177711
2.48285 0.180723
2.55053 0.183735
2.61144 0.186747
2.64217 0.189759
2.76536 0.192771
2.77043 0.195783
2.77781 0.198795
2.87997 0.201807
2.92135 0.204819
2.97706 0.207831
2.98788 0.210843
2.99032 0.213855
3.02666 0.216867
3.10016 0.21988
3.11626 0.222892
3.24311 0.225904
3.24762 0.228916
3.35187 0.231928
3.42995 0.23494
3.55808 0.237952
3.57348 0.240964
3.59282 0.243976
3.79712 0.246988
3.8214 0.25
3.88709 0.253012
3.96639 0.256024
4.0494 0.259036
4.08087 0.262048
4.13564 0.26506
4.14576 0.268072
4.16607 0.271084
4.17244 0.274096
4.28025 0.277108
4.29289 0.28012
4.55505 0.283133
4.58485 0.286145
4.68076 0.289157
4.70014 0.292169
4.8822 0.295181
4.89524 0.298193
5.03691 0.301205
5.1029 0.304217
5.11521 0.307229
5.4787 0.310241
6.07963 0.313253
6.11647 0.316265
6.70965 0.319277
6.8144 0.322289
6.85867 0.325301
6.92471 0.328313
7.1145 0.331325
7.23123 0.334337
7.27985 0.337349
7.33364 0.340361
7.33634 0.343373
7.83879 0.346386
8.09228 0.349398
8.48201 0.35241
8.93603 0.355422
9.60989 0.358434
9.64741 0.361446
9.67284 0.364458
10.1317 0.36747
10.3715 0.370482
10.4863 0.373494
11.1573 0.376506
11.2362 0.379518
11.2748 0.38253
11.3783 0.385542
11.8617 0.388554
12.0355 0.391566
12.0428 0.394578
12.712 0.39759
12.7895 0.400602
13.392 0.403614
13.4935 0.406627
13.8269 0.409639
14.5856 0.412651
14.8659 0.415663
16.1467 0.418675
16.4046 0.421687
16.5773 0.424699
16.7476 0.427711
16.8646 0.430723
17.3962 0.433735
17.5985 0.436747
17.6628 0.439759
18.3834 0.442771
18.6281 0.445783
19.0267 0.448795
19.0808 0.451807
19.2927 0.454819
21.1024 0.457831
21.2565 0.460843
22.598 0.463855
22.647 0.466867
23.3829 0.46988
23.8769 0.472892
24.0666 0.475904
26.1352 0.478916
27.1581 0.481928
27.5312 0.48494
28.0105 0.487952
29.2368 0.490964
30.8823 0.493976
33.4061 0.496988
33.465 0.5
33.8161 0.503012
36.8378 0.506024
36.8807 0.509036
36.9841 0.512048
41.4756 0.51506
49.8765 0.518072
52.3727 0.521084
57.2897 0.524096
59.9874 0.527108
66.8245 0.53012
71.5779 0.533133
79.2077 0.536145
84.9437 0.539157
88.7186 0.542169
91.7007 0.545181
99.3079 0.548193
108.207 0.551205
116.688 0.554217
121.501 0.557229
123.277 0.560241
132.745 0.563253
135.604 0.566265
136.612 0.569277
143.63 0.572289
152.749 0.575301
154.238 0.578313
161.415 0.581325
169.965 0.584337
186.954 0.587349
240.003 0.590361
346.08 0.593373
351.592 0.596386
357.748 0.599398
618.536 0.60241
705.267 0.605422
762.069 0.608434
843.93 0.611446
882.013 0.614458
1047.82 0.61747
1053.62 0.620482
1700.85 0.623494
1729.29 0.626506
2372.27 0.629518
2452.03 0.63253
3168.73 0.635542
3449.4 0.638554
3700 0.638554
};
\addlegendentry{\textsf{SCIP}}
\addplot [ultra thick, ecdfcolorc, const plot mark left, dashed]
table {%
1 0.840361
1.00969 0.843373
1.03175 0.846386
1.07499 0.849398
1.08636 0.85241
1.14803 0.855422
1.1849 0.858434
1.19239 0.861446
1.23364 0.864458
1.50886 0.86747
1.65231 0.870482
1.86995 0.873494
1.97932 0.876506
1.98557 0.879518
2.18331 0.88253
2.68957 0.885542
2.77022 0.888554
2.78698 0.891566
3.07301 0.894578
3.18651 0.89759
3.39323 0.900602
5.09922 0.903614
8.23993 0.906627
8.456 0.909639
8.7922 0.912651
13.7371 0.915663
14.9585 0.918675
17.3291 0.921687
18.4957 0.924699
23.2118 0.927711
24.1685 0.930723
31.0479 0.933735
33.6962 0.936747
36.1308 0.939759
52.939 0.942771
71.8771 0.945783
72.4383 0.948795
101.586 0.951807
179.418 0.954819
593.802 0.957831
625.359 0.960843
1017.77 0.963855
2636.87 0.966867
3700 0.966867
};
\addlegendentry{\textsf{SCIP-FF}}
\end{axis}

\end{tikzpicture}
  \end{minipage}
  \hfill
  \begin{minipage}{0.49\textwidth}
    \centering
    \input{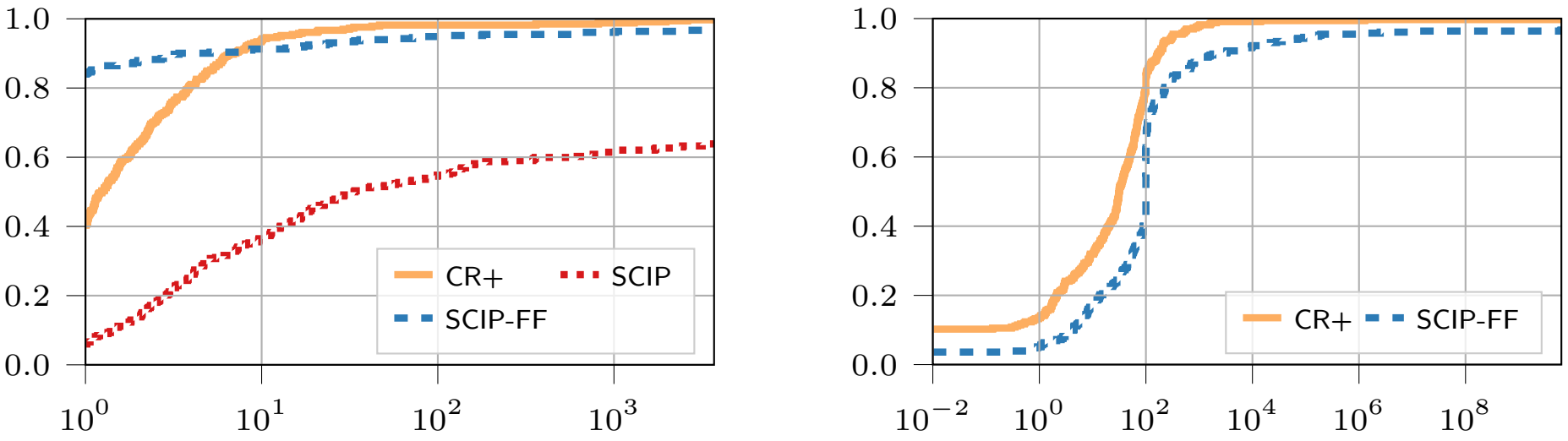}
  \end{minipage}
  \caption{ECDFs of runtimes in seconds (left) and relative gaps
    in percent (right) for the
    332 instances of the test set on which each of
      \textsf{CR+}, \textsf{SCIP}, and \textsf{SCIP-FF} computed a
      feasible point or reached the time limit.}
  \label{fig:runtimes_gaps}
\end{figure}

Figure~\ref{fig:runtimes_gaps} reports runtimes and gaps for the
332 instances of our test set on which each of
  \textsf{CR+}, \textsf{SCIP}, and \textsf{SCIP-FF} either computed a
  feasible point or terminated due to the time limit.
It can be seen that the local method~\textsf{CR+} and the
heuristic~\textsf{SCIP-FF} terminate within 10 seconds for more than
90\,\% of these instances.
The ECDFs of \textsf{CR+} and \textsf{SCIP-FF} cross at about
  7 seconds, where \textsf{SCIP-FF} performs better than \textsf{CR+}
  below and \textsf{CR+} performs better than \textsf{SCIP-FF} above.
Moreover, \textsf{SCIP-FF} finds a feasible point for almost all
instances in our test set; see Table~\ref{tab:term_cond}.
In the right panel of Figure~\ref{fig:runtimes_gaps}, we compare the
relative gap between the objective value~$f$ of the computed
feasible point and the best-known incumbent objective
value~$f^*$ reported on the \textsf{MINLPLib} website
(\url{https://www.minlplib.org}).
The relative gap is
\begin{equation*}
  \begin{cases}
    |f^* - f| / |f^*|, & \text{if } |f^*| \geq 10^{-3}, \\
    |f^* - f|, & \text{otherwise},
  \end{cases}
\end{equation*}
and the figure shows this value in percent.
  A run without a feasible point has an infinite gap.
Note that we exclude \textsf{SCIP} from this plot, since it is a
  global method, in contrast to \textsf{CR+} and \textsf{SCIP-FF}.
We observe that the solutions produced by \textsf{CR+} are of
better quality compared to \textsf{SCIP-FF}, with a
  median gap of 31.5\,\% for \textsf{CR+} and 100\,\% for
  \textsf{SCIP-FF}.
  However, the gap is at most 10\,\% on only 32\,\% of the instances
  for \textsf{CR+} and on only 17\,\% for \textsf{SCIP-FF}.
This behavior is expected since \textsf{SCIP-FF} computes feasible
points without guarantee of local optimality, whereas \textsf{CR+}
aims to compute KKT points of the continuous
reformulation.

Let us finally mention that we also tested whether we could improve the
runtimes of \textsf{SCIP} by warm-starting it with a solution
computed with \textsf{CR+}.
Unfortunately, the initial incumbent provided by \textsf{CR+}
was usually not good enough to noticeably reduce the number of
branch-and-bound nodes used by \textsf{SCIP}.
For almost all instances, warm-starting did not reduce the
runtime.

\section{Conclusion}
\label{sec:conclusion}

We have analyzed constraint qualifications (CQs) for the continuous
  reformulation of MBNLPs that replaces the binary conditions by the
  equations \mbox{$x_i(1-x_i) = 0$} and drops the redundant bounds
  \mbox{$0 \leq x_i \leq 1$} of the classic MPCC reformulation.
  We have shown that LICQ, MFCQ, and ACQ of the reformulation hold at
  a feasible point if the corresponding C-LICQ, C-MFCQ, or C-ACQ
  w.r.t.\ the continuous variables is satisfied there;
  see Theorems~\ref{theorem:LICQ}, \ref{theorem:MFCQ},
  and~\ref{theorem:ACQ}.
  Hence, the CQs of the reformulation can be guaranteed from the
  original MBNLP.
  As a consequence, we obtained KKT conditions for the MBNLP itself;
  see Theorem~\ref{theorem:KKT}.
  Active constraints that only depend on the binary variables violate
  C-LICQ and C-MFCQ but can be relaxed without changing the feasible
  binary vectors; see Remarks~\ref{remark:binary_only}
  and~\ref{remark:GDP}.

In the numerical study on instances from the \textsf{MINLPLib},
  \textsf{Ipopt} applied to the reformulation (\textsf{CR}) terminates
  successfully on relatively few instances.
  It can stop at locally infeasible points with some binary variable
  at $1/2$, where the equality-constraint Jacobian is rank
  deficient and which are not covered by the CQ
  results for feasible points.
  Restarting failed runs from a repaired, rounded solution of the
  continuous relaxation (\textsf{CR+}) solves substantially more
  instances.
  On the 332-instance subset shown in
  Figure~\ref{fig:runtimes_gaps}, \textsf{SCIP-FF} has the higher
  runtime ECDF below approximately seven seconds, whereas
  \textsf{CR+} has the higher ECDF above this threshold and returns
  points of better objective quality.

Since the success rate of \textsf{CR+} and the gap of its points
  to the best-known objective values leave room for improvement, one
  promising direction for future research is the development of better
  start strategies for \textsf{Ipopt} on the reformulation.
  For example, the points of \textsf{CR+} were usually not good
  enough as initial incumbents to reduce the number of nodes of
  \textsf{SCIP}.
  Moreover, our LICQ and MFCQ results do not apply if C-LICQ and C-MFCQ fail for
  every binary vector, which is the case if there are more equality
  constraints than continuous variables, even after relaxing
  binary-only constraints. However, C-ACQ and the ACQ-based KKT
  result may still apply.
  Finally, bounded integer variables can be handled by their binary
  expansion, whereas unbounded integer variables are not covered by our
  results and are left for future research.

\section*{Acknowledgements}

The computations were executed on the high-performance cluster
``Elwetritsch'' at RPTU Kaiserslautern-Landau, which is part of the ``Alliance
of High Performance Computing Rheinland-Pfalz'' (AHRP).
We kindly acknowledge the support of RHRZ.

\section*{Use of AI}

During the preparation of this manuscript, the authors used OpenAI’s
Codex and Anthropic's Claude to assist with reviewing mathematical
arguments, checking bibliographic information and links, and improving
language and presentation. The authors critically reviewed the AI-assisted
suggestions and revisions and take full responsibility for the content
of the manuscript.

\printbibliography

\enlargethispage{1cm}

\end{document}